\documentclass[11pt]{article}
\usepackage[margin=1.1in]{geometry}
\usepackage{amsmath,amssymb,amsthm}
\usepackage[shortlabels]{enumitem}
\usepackage{tikz}
\usepackage[colorlinks=true,linkcolor=blue!50!black,citecolor=green!40!black,urlcolor=blue!50!black]{hyperref}

\newtheorem{theorem}{Theorem}[section]
\newtheorem{proposition}[theorem]{Proposition}
\newtheorem{lemma}[theorem]{Lemma}

\newtheorem{conjecture}[theorem]{Conjecture}
\newtheorem{problem}[theorem]{Problem}
\theoremstyle{definition}
\newtheorem{definition}[theorem]{Definition}
\newtheorem{example}[theorem]{Example}
\newtheorem{remark}[theorem]{Remark}

\newcommand{\F}{\mathcal{F}}
\newcommand{\R}{\mathbb{R}}
\newcommand{\Z}{\mathbb{Z}}
\newcommand{\sd}{\mathbin{\triangle}}
\newcommand{\bd}{\partial G}
\newcommand{\fin}[1]{[#1]^{<\omega}}
\newcommand{\cl}{\operatorname{cl}}

\title{Cycle double covers of infinite planar graphs (revised)}
\author{Mohammad Javaheri\\[2pt]
\small Department of Mathematics and Statistics, Siena University\\
\small 515 Loudon Road, Loudonville, NY 12211, USA\\
\small \texttt{mjavaheri@siena.edu}}
\date{Revised, December 2026}

\begin{document}
\maketitle

\begin{abstract}
A cycle double cover of a graph is a family of finite cycles that together cover
every edge exactly twice. We study cycle double covers of infinite planar graphs.
We prove that every infinite $2$-connected plane graph without edge accumulation
points whose boundary has finitely many components has a cycle double cover.
Combined with a theorem of Thomassen, this shows that every connected locally finite
bridgeless graph with a $2$-basis and finitely many ends has a cycle double cover. We
also show that in such plane graphs every finite family of edge-disjoint cycles
avoiding the boundary extends to a cycle double cover. The
main tool is a reformulation of cycle double covers of plane graphs as labellings
of the faces by finite sets in which adjacent faces receive sets with symmetric
difference of size two.


\end{abstract}

%==========================================================================
\section{Introduction}\label{sec:intro}

All graphs may have loops and parallel edges. A graph is \emph{$2$-connected} if it
has at least three vertices, no loops and no cut vertex; parallel edges are allowed. A \emph{circuit} is a connected
$2$-regular finite subgraph. A \emph{cycle} is a finite even subgraph, i.e.\ a finite
subgraph in which every vertex has even degree; we identify a cycle with its edge
set. Every nonempty cycle is an edge-disjoint union of circuits. The cycles of a graph
form a vector space over $\Z_2$, the \emph{cycle space}, whose addition is the
symmetric difference $\sd$ of edge sets.

A \emph{cycle double cover} (CDC) of a graph $G$ is a family of nonempty cycles of
$G$ (repetitions allowed) such that every edge of $G$ lies in exactly two members of
the family. Decomposing each member into circuits shows that $G$ has a CDC by cycles
if and only if it has one by circuits. A graph is \emph{bridgeless} if the removal of
no edge increases the number of connected components. Bridgelessness is clearly
necessary for the existence of a CDC.

\begin{conjecture}[Szekeres~\cite{Sze73}, Seymour~\cite{Sey79}]
Every finite bridgeless graph has a cycle double cover.
\end{conjecture}

The conjecture is open. A smallest counterexample, with respect to the number of
edges, is known to be simple, cubic, cyclically $4$-edge-connected and not
$3$-edge-colourable~\cite{Jaeger85,Zhang97}. Its girth is at least
$12$~\cite{Goddyn85,Huck00}. In particular it
is a snark. Tait~\cite{Tait1880} showed that the Four Colour Theorem is equivalent
to the statement that every bridgeless cubic planar graph is $3$-edge-colourable.
So snarks are non-planar. For a long time only a handful of snarks were known, until
Isaacs~\cite{Isaacs75} constructed infinite families of them. Jaeger and Swart~\cite{JS80}
conjectured that every snark has girth at most $6$. Together with the girth bound
above this would have implied the CDC conjecture. However, Kochol~\cite{Kochol96}
constructed snarks of arbitrarily large girth.

Another approach goes through nowhere-zero flows. By a theorem of
Tutte~\cite{Tutte54}, nowhere-zero $k$-flows of a finite bridgeless plane graph
correspond to proper $k$-colourings of its faces. Tutte conjectured that every
bridgeless graph has a nowhere-zero $5$-flow. Jaeger~\cite{Jaeger79} proved that
every bridgeless graph has a nowhere-zero $8$-flow, and Seymour~\cite{Sey81} that
it has a nowhere-zero $6$-flow. A graph has a nowhere-zero $4$-flow if and only if it
has a CDC consisting of three cycles~\cite{Jaeger85}. Flow theorems also yield cycle
covers of higher multiplicity: every bridgeless graph can be covered four times by
seven even subgraphs~\cite{BJJ83} and six times by ten even
subgraphs~\cite{Fan92}. For surveys see~\cite{Jaeger85,Zhang97,Zhang12}.

\subsection*{Infinite planar graphs}

In this paper we study cycle double covers of \emph{infinite} planar graphs. We
always require the members of a CDC to be \emph{finite} cycles. A \emph{plane graph}
is a graph whose vertices are points of $\R^2$ and whose edges are simple arcs
joining their endpoints, such that no edge meets a vertex or another edge except at
its endpoints. A graph is \emph{planar} if it is isomorphic to a plane graph.
Kuratowski's characterisation of planar graphs extends to infinite graphs
(Dirac and Schuster~\cite{DS54}), and so does F\'ary's theorem on straight-line drawings
(Thomassen~\cite{Thomassen77}).

A point $p\in\R^2$ is a \emph{vertex accumulation point} (VAP) of a plane graph $G$
if every neighbourhood of $p$ contains infinitely many vertices of $G$. It is an
\emph{edge accumulation point} (EAP) if every neighbourhood of $p$ meets infinitely
many edges. A set $\mathcal B$ of cycles of $G$ is a \emph{$2$-basis} if every cycle
is a finite sum of members of $\mathcal B$ and every edge lies in at most two members
of $\mathcal B$. MacLane~\cite{MacLane37} proved that a finite graph is planar if and only if
it has a $2$-basis. In the infinite case the existence of a $2$-basis is more
restrictive. Thomassen~\cite{Thomassen80} showed that an infinite $2$-connected graph
has a plane embedding without VAPs if and only if its cycle space has a $2$-basis
consisting of circuits. For locally finite graphs the embedding can moreover be chosen
without EAPs, with the members of the $2$-basis as its facial
cycles~\cite{Thomassen80}; see~\cite[Theorem~3.1]{CGMT} for this formulation. A
$2$-basis consisting of cycles can always be replaced by one consisting of circuits,
by splitting each member into edge-disjoint circuits. Bruhn and
Stein~\cite{BruhnStein06} gave a version of MacLane's criterion for locally finite
graphs in terms of the topological cycle space of Diestel and K\"uhl~\cite{DK04a},
which contains infinite circles. Here we use only finite cycles.

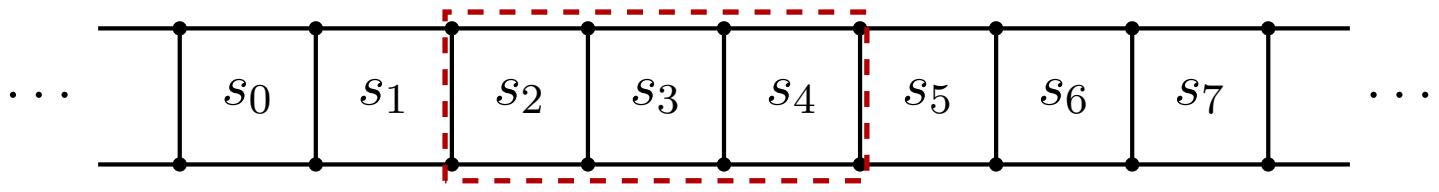
\begin{figure}[ht]
\centering
\begin{tikzpicture}[scale=0.9]
\foreach \x in {0,...,8} {\draw[thick] (\x,0)--(\x,1); \fill (\x,0) circle (1.5pt); \fill (\x,1) circle (1.5pt);}
\draw[thick] (-0.6,0)--(8.6,0); \draw[thick] (-0.6,1)--(8.6,1);
\node at (-1,0.5) {$\cdots$}; \node at (9,0.5) {$\cdots$};
\foreach \x/\l in {0/s_{0},1/s_{1},2/s_{2},3/s_{3},4/s_{4},5/s_{5},6/s_{6},7/s_{7}} {\node at (\x+0.5,0.5) {$\l$};}
\draw[dashed,red!70!black,line width=1pt] (1.95,-0.12) rectangle (5.05,1.12);
\end{tikzpicture}
\caption{The double ladder. The facial cycles do not form a CDC, because the rail
edges lie in only one face. A CDC is given by the squares $s_{2i+1}$ together with
the $8$-cycles $s_{2i}+s_{2i+1}+s_{2i+2}$; the dashed one is
$s_{2}+s_{3}+s_{4}$ (Example~\ref{ex:ladder}).}
\label{fig:ladder}
\end{figure}

For a finite $2$-connected plane graph the boundaries of the faces (including the
unbounded one) form a CDC. For an infinite plane graph this fails in general.
Consider the double ladder, i.e.\ the Cartesian product of a two-way infinite path
with an edge, drawn in the plane as in Figure~\ref{fig:ladder}. It has no unbounded
face bounded by a cycle. The edges of its two rails lie in a single face each, so
the facial cycles cover them only once.

The Four Colour Theorem does not settle the infinite case either. By the theorem of
de~Bruijn and Erd\H{o}s~\cite{dBE51}, the faces of every infinite $2$-connected plane
graph without EAPs can be properly $4$-coloured, since every finite part of its face
adjacency graph is planar and loopless. The resulting nowhere-zero $\Z_2^2$-flow gives
three even subgraphs covering every edge twice, but these subgraphs may have
infinite components. In the ladder, for example, the rails are infinite components.

\subsection*{Main results}

Let $G$ be a plane graph. A \emph{face} of $G$ is the closure of a bounded component
of $\R^2\setminus G$; the unbounded components are the \emph{outer regions}. The
\emph{boundary} $\bd$ of $G$ is the union of all edges that lie on the boundary of
an outer region. Equivalently (Lemma~\ref{lem:faces}), it is the union of the edges
contained in exactly one face. For a finite plane graph we regard the unbounded
component as a face as well, so that $\bd=\emptyset$.

For a locally finite connected graph $G$, the \emph{number of ends} of $G$ is the
supremum, over all finite sets $S$ of vertices, of the number of infinite components
of $G-S$. A graph is \emph{$k$-indivisible} if deleting finitely many vertices
always leaves at most $k-1$ infinite components. So a locally finite connected graph
is $k$-indivisible for some $k$ if and only if it has finitely many ends.

\begin{theorem}\label{thm:A}
Let $G$ be an infinite $2$-connected plane graph without edge accumulation points.
If $\bd$ has finitely many components, then $G$ has a cycle double cover.
\end{theorem}

\begin{theorem}\label{thm:B}
Every connected locally finite bridgeless graph with a $2$-basis and finitely many
ends has a cycle double cover. In particular, every connected locally finite
bridgeless graph with a $2$-basis that is $k$-indivisible for some $k$ has a cycle
double cover.
\end{theorem}

The hypotheses of Theorems~\ref{thm:A} and~\ref{thm:B} are linked by
Proposition~\ref{prop:ends}. For $G$ as in Theorem~\ref{thm:A}, the number of ends
of $G$ equals $\max\{1,c\}$, where $c$ is the number of components of $\bd$. If $\bd$
has infinitely many components, then $G$ has infinitely many ends.

We also prove a strong version, in the spirit of the strong CDC
conjecture~\cite{Fleischner86,Zhang12}.

\begin{theorem}\label{thm:C}
Let $G$ be as in Theorem~\ref{thm:A} and let $\mathcal S$ be a finite family of
pairwise edge-disjoint nonempty cycles of $G$, none of which meets $\bd$. Then $G$
has a cycle double cover containing every member of $\mathcal S$.
\end{theorem}

The extension of Theorem~\ref{thm:C} to infinite families is discussed in
Section~\ref{sec:final}.

The main tool is Proposition~\ref{prop:labels}. A CDC of a plane graph is
the same thing as an assignment of finite sets to faces such that adjacent faces get
sets whose symmetric difference has exactly two elements, faces on the boundary get
two-element sets, and every element is used only finitely often. This reduces the
verification of a proposed CDC to a local computation. To build such labellings we
cut the graph into finite \emph{rooms} by \emph{walls}. A wall is the set of faces
meeting a path that joins two boundary vertices. The faces of a wall are labelled with
the help of the Four Colour Theorem (Lemma~\ref{lem:walllabel}).

We also discuss a quantitative question. Conjecture~\ref{conj:short} asks for
CDCs of finite plane graphs with bounded face sizes by cycles of bounded length.
Proposition~\ref{prop:compact} shows by a compactness argument that it would imply
Theorem~\ref{thm:A} for graphs with bounded face sizes, without any assumption on
the boundary.

\paragraph{Organisation.} Section~\ref{sec:prelim} collects topological facts about
infinite plane graphs and the reductions to the $2$-connected cubic case.
Section~\ref{sec:labels} introduces face labellings. Section~\ref{sec:walls}
constructs walls and rooms. Section~\ref{sec:proofs} proves the main results,
Section~\ref{sec:short} discusses short cycle double covers, and
Section~\ref{sec:final} contains open problems.

%==========================================================================
\section{Preliminaries}\label{sec:prelim}

\subsection{Faces and the boundary}

Let $G$ be a plane graph. We write $\F=\F(G)$ for the set of faces and
$\Pi=\Pi(G)=\bigcup\F$. Two faces are \emph{adjacent} if they share an edge. A face
is a \emph{boundary face} if it contains an edge of $\bd$, and an \emph{interior
face} otherwise. For $\mathcal H\subseteq\F$ let $N[\mathcal H]$ be the set of faces
that belong to $\mathcal H$ or are adjacent to a face of $\mathcal H$. We say
$\mathcal H$ is \emph{connected} if it induces a connected subgraph of the face
adjacency graph.

\begin{lemma}\label{lem:lf}
Let $G$ be a plane graph without isolated vertices and without EAPs. Then every
compact subset of $\R^2$ meets only finitely many vertices, edges and faces of $G$.
In particular, $G$ is locally finite and has no VAPs. If $G$ is connected, then it
is countable.
\end{lemma}

\begin{proof}
Suppose a compact set $K$ meets infinitely many edges $e_1,e_2,\dots$ in points
$x_i$. Then any accumulation point of $(x_i)$ is an EAP. Infinitely many vertices
in $K$ would be incident with infinitely many edges meeting $K$. For faces, cover $K$
by finitely many closed discs $B_1,\dots,B_m$. A face meeting $B_l$ either contains
$B_l$, or contains a frontier point in $B_l$ and hence an edge meeting $B_l$. Only
finitely many edges meet $\bigcup_lB_l$, and each edge lies on at most two faces (each
face is the closure of a component of $\R^2\setminus G$, and an edge has two sides).
At most one face contains a given disc $B_l$ as a subset, since distinct faces have
disjoint interiors. So only finitely many faces meet $K$. Countability follows from
local finiteness and connectivity.
\end{proof}

Hence ``without accumulation points'' and ``without EAPs'' mean the same for graphs
without isolated vertices.

\paragraph{Corners.} Let $G$ be a plane graph without EAPs and $v$ a vertex of degree
$k$ which is not incident with a loop. Let $G_v$ be the finite plane graph formed by
$v$, its incident edges and their other ends. By the Jordan--Schoenflies theorem,
every finite plane graph is equivalent to one with polygonal edges: there is a
homeomorphism $h$ of $\R^2$ such that $h(G_v)$ is polygonal~\cite[Ch.~2]{MoharThomassen}.
By Lemma~\ref{lem:lf}, the vertices and the edges not incident with $v$ have positive
distance from $v$. So a sufficiently small round disc $B$ around $h(v)$ meets $h(G)$
in $k$ straight segments from $h(v)$ to $\partial B$. Then $D=h^{-1}(B)$ is a closed
disc, bounded by a Jordan curve, whose intersection with $G$ is a \emph{star}: $k$
arcs from $v$ to $\partial D$, pairwise meeting only in $v$, which are initial
segments of the $k$ edges at $v$. We call such a $D$ a \emph{star disc} at $v$. It can
be chosen inside any given neighbourhood of $v$. The $k$ components of $D\setminus G$
are the \emph{corners} at $v$. Each corner lies in one component of
$\R^2\setminus G$, and the cyclic order of the arcs around $\partial D$ is the
\emph{rotation} at $v$. A corner is \emph{outer} if it lies in an outer region.

From now on, a $2$-connected graph has at least three vertices and no loops (see
Section~\ref{sec:intro}).

\begin{lemma}\label{lem:faces}
Let $G$ be an infinite $2$-connected plane graph without EAPs.
\begin{enumerate}[(a)]
\item Every bounded component $\Theta$ of $\R^2\setminus G$ is the interior of a
circuit of $G$. Consequently every face is a closed disc bounded by a circuit
(its \emph{facial cycle}, also denoted by $f$).
\item Every edge lies in one or two faces. If it lies in two faces, they are distinct.
An edge lies in exactly one face if and only if it lies on the boundary of an outer
region.
\item The facial cycles generate the cycle space, and every edge lies in at most two
of them. So they form a $2$-basis. Moreover, for every nonempty finite
$\mathcal D\subseteq\F$ the cycle $\sum_{f\in\mathcal D}f$ is nonempty. Hence every
cycle has a unique representation as a finite sum of facial cycles.
\item No component of $\R^2\setminus G$ contains two different corners at the same
vertex. Every vertex has at most one outer corner.
\item The face adjacency graph is connected.
\end{enumerate}
\end{lemma}

\begin{proof}
We first prove the first statement of (d). Suppose a component $\Theta$ of
$\R^2\setminus G$ contains two different corners at a vertex $x$. Choose points $a,b$ in
these corners, an arc from $a$ to $b$ in the open connected set $\Theta$, and arcs from
$a$ and $b$ to $x$ inside the corners. These can be combined into a simple closed
curve $J$ that meets $G$ only in $x$. We may choose $J$ so that, inside a small star
disc $D$ at $x$, it consists of two arcs from $x$ to $\partial D$, one in each of the two
corners: shrink $D$ until it avoids the arc from $a$ to $b$, and replace the parts of
$J$ inside $D$ accordingly. Then $J$ splits $D$ into two parts, each containing at least
one of the arcs of the star. So the edges at $x$ are split into two nonempty groups
lying on different sides of $J$. Their other ends, which differ from $x$, then lie on
different sides of $J$. Since $J$ meets $G$ only in $x$, they lie in different
components of $G-x$. So $x$ is a cut vertex, a contradiction.

(a) Since $\cl\Theta$ is compact, Lemma~\ref{lem:lf} shows that the frontier of
$\Theta$ is a finite subgraph $B$. Suppose some edge $e$ of $B$ had $\Theta$ on both
sides. Then a simple closed curve in $\Theta\cup e$ crossing $e$ once would separate
the ends of $e$ in $G-e$, so $e$ would be a bridge. By the first part of (d), $\Theta$
meets exactly one corner at each vertex of $B$. So every vertex of $B$ has degree $2$
in $B$, and $B$ is a disjoint union of circuits $C_1,\dots,C_m$. Suppose $m\ge2$. At
every vertex of $C_2$, the set $\Theta$ meets only the corner between the two edges of
$C_2$. So every other edge of $G$ at a vertex of $C_2$ leaves $C_2$ into the side of
$C_2$ not containing $\Theta$. The circuit $C_1$ lies in the closure of $\Theta$, and
hence on the side of $C_2$ containing $\Theta$. Therefore no path of $G$ joins $C_2$
to $C_1$, contradicting the connectedness of $G$. So $B$ is a single circuit, and
$\Theta$, being a component of the complement of $G$ with frontier $B$, is its interior.

(b) The bridge argument in (a) applies to every component of $\R^2\setminus G$. So the
two sides of an edge lie in different components. By $2$-connectivity every edge $e$
lies on a circuit $C$. The side of $e$ facing the interior of $C$ lies in a bounded
component, hence in a face. The last statement is immediate.

(c) If $C$ is a circuit, the closed interior of $C$ contains finitely many faces by
Lemma~\ref{lem:lf}, and $C$ is their sum. Every cycle is a sum of circuits, so the
facial cycles generate. Now let $\mathcal D\ne\emptyset$ be finite. The set
$\bigcup\mathcal D$ is compact and nonempty, and it is not all of $\R^2$ since $G$ is
infinite. So it has a boundary point on some edge $e$. Either $e$ separates a face of
$\mathcal D$ from a face not in $\mathcal D$, or $e$ lies on an outer region and in a
face of $\mathcal D$. In both cases $e\in\sum_{f\in\mathcal D}f$.

(d), second statement. Suppose $v$ has two outer corners $c_1\ne c_2$. In the rotation
at $v$, the edges between $c_1$ and $c_2$ form two nonempty groups $A$ and $B$. Choose
edges $vx\in A$ and $vy\in B$. Since $G-v$ is connected, it contains an $x$--$y$ path
$P$, and $C=vxPyv$ is a circuit. In a star disc at $v$, the two edges of $C$ at $v$
separate $c_1$ from $c_2$. So one of these corners lies in the bounded interior of $C$.
The outer region containing that corner is connected and disjoint from $C$, so it lies
in the interior of $C$ and is bounded. This is a contradiction.

(e) Let $v$ be a vertex. Two consecutive corners at $v$ are separated by an edge $e$.
If both corners lie in faces, then both faces contain $e$, so they are adjacent, or
equal, which (b) excludes. By (d) at most one corner at $v$ is outer, so the faces at
$v$, taken in the rotation, form a sequence in which consecutive faces are adjacent.
Hence all faces at $v$ lie in one component of the face adjacency graph. Now let $f,g$
be faces, and pick edges $e\subseteq f$ and $e'\subseteq g$. Since $G$ is connected,
there is a sequence of edges from $e$ to $e'$ in which consecutive edges share a
vertex. Every edge lies in a face by (b), and faces containing consecutive edges are
faces at a common vertex. So $f$ and $g$ lie in the same component.
\end{proof}

From now on in this section $G$ is an infinite $2$-connected \emph{cubic} plane graph
without EAPs.

\begin{lemma}\label{lem:cubic}
\begin{enumerate}[(a)]
\item Every vertex has at most one outer corner. Any two faces containing a common
vertex are adjacent. Hence any two faces with a common point are adjacent or equal.
\item The face adjacency graph is connected. The interior $\operatorname{int}\Pi$ is
connected, and $\Pi$ is closed. The topological frontier of $\Pi$ is $\bd$.
\item Every component of $\bd$ is a double ray (a two-way infinite path), and every
vertex of $\bd$ has exactly two incident edges in $\bd$.
\item Let $S^2=\R^2\cup\{\infty\}$. For every component $R$ of $\bd$, the set
$\widehat R=R\cup\{\infty\}$ is a simple closed curve in $S^2$. The component of
$S^2\setminus\widehat R$ not containing $\operatorname{int}\Pi$ is an outer region,
whose frontier in $S^2$ is $\widehat R$. Every outer region arises in this way from
exactly one component of $\bd$.
\end{enumerate}
\end{lemma}

\begin{proof}
(a) The first statement is Lemma~\ref{lem:faces}(d). The faces at $v$ occupy at least
two of the three corners, and any two of these corners are separated by an edge at $v$
lying in both faces.

(b) Connectivity of the face adjacency graph is Lemma~\ref{lem:faces}(e). The set
$\operatorname{int}\Pi$ is the union of the interiors of faces, the relative interiors
of edges lying in two faces, and the vertices without outer corner. It is connected
because the face adjacency graph is. $\Pi$ is closed since every compact set meets
only finitely many faces (Lemma~\ref{lem:lf}). A point of an edge of $\bd$ is a limit
of points of an outer region. Every other point of $\Pi$ is interior, by
Lemma~\ref{lem:faces}(b) and (a).

(c) By (a), every vertex has degree $0$ or $2$ in $\bd$. So each component of $\bd$ is
a circuit or a double ray. Suppose some component $C$ is a circuit. An outer region
cannot lie inside $C$, since it is unbounded. So every edge of $C$ has a face on its
inner side and an outer region on its outer side. If some vertex $x\in C$ sent its
third edge outside $C$, both corners at $x$ outside $C$ would be outer, contradicting
(a). So all third edges at vertices of $C$ point inside $C$. Then $G$ lies in the
closed interior of $C$, which contains only finitely many vertices. This contradicts
the infiniteness of $G$.

(d) By Lemma~\ref{lem:lf}, $R$ is a closed subset of $\R^2$ that leaves every compact
set in both directions. So $\widehat R$ is a simple closed curve. Let
$X=\bd\cup\{\infty\}$; it is closed in $S^2$ because $\bd$ is a locally finite union
of edges. We have $S^2\setminus X=\operatorname{int}\Pi\,\sqcup\,\bigcup(\text{outer
regions})$, and outer regions are disjoint from $\Pi$. So by (b),
$U=\operatorname{int}\Pi$ is a component of $S^2\setminus X$, and the other components
are the outer regions. By the Jordan curve theorem, $S^2\setminus\widehat R$ consists
of two components. Let $E$ be the one not containing $U$.

We claim $E\cap X=\emptyset$. Let $R'\ne R$ be another component of $\bd$. Then $R'$
is connected and disjoint from $\widehat R$, so it lies on one side of $\widehat R$.
Points of $U$ close to $R'$ lie on the same side. These points are not in $E$, so
$R'\cap E=\emptyset$. Hence $E$ is a connected open subset of $S^2\setminus X$
disjoint from $U$. Its frontier $\widehat R$ lies in $X$, so $E$ is a whole
component, i.e.\ an outer region.

Conversely, let $O$ be an outer region and let $e$ be an edge of $\bd$ on its frontier.
At an end $v$ of $e$, the unique outer corner lies between the two edges of $\bd$ at
$v$. So the next edge of $\bd$ at $v$ also borders $O$, and $O$ is bordered by the
whole component $R$ containing $e$. Near $e$, the region $O$ lies on the side of
$\widehat R$ opposite to $U$, so $O=E$.
\end{proof}

\begin{lemma}\label{lem:model}
Suppose $\bd$ has exactly $c$ components $R_1,\dots,R_c$, where $1\le c<\infty$. Then
there exist points $p_1,\dots,p_c$, in this cyclic order on the boundary circle of the
closed unit disc $\overline{\mathbb D}$, and a homeomorphism
\[
\Phi:\Pi\longrightarrow \overline{\mathbb D}\setminus\{p_1,\dots,p_c\}.
\]
After renumbering, $\Phi$ maps $R_j$ onto the open arc $A_j$ of $\partial\mathbb D$
from $p_j$ to $p_{j+1}$, with indices modulo $c$. Moreover, $\Phi^{-1}$ extends to a
continuous surjection $\overline\Phi:\overline{\mathbb D}\to\Pi\cup\{\infty\}$ with
$\overline\Phi(p_j)=\infty$ for all $j$.
\end{lemma}

\begin{proof}
\emph{The graph $Y$.} Let $Y=\bigcup_i\widehat R_i\subseteq S^2$. We regard $Y$ as a
finite graph embedded in $S^2$, with the single vertex $\infty$ and the $c$ loops
$\widehat R_i$. We have $S^2\setminus Y=S^2\setminus X$ with $X$ as in the proof of
Lemma~\ref{lem:cubic}(d). So the faces of $Y$ are $U=\operatorname{int}\Pi$ and the
outer regions $E_1,\dots,E_c$, where $E_i$ is the component of $S^2\setminus\widehat
R_i$ not containing $U$ and has frontier $\widehat R_i$. Subdivide each loop
$\widehat R_i$ by two vertices of $R_i$, so that $Y$ has no loops, and take a star disc
$D$ at $\infty$, using a chart of $S^2$ around $\infty$. It meets $Y$ in $2c$ arcs, the
ends of the loops. The two ends of $\widehat R_i$ split $D$ into two parts. The face $E_i$
meets only one of them, and the ends of the other loops lie in the other part, since
they are disjoint from $E_i$. So $E_i$ occupies exactly one corner at $\infty$, and
that corner lies between the two ends of $\widehat R_i$, which are therefore
consecutive in the rotation at $\infty$. The remaining $c$ corners lie in $U$. After
renumbering, the rotation at $\infty$ is
$(r_1,r_1',r_2,r_2',\dots,r_c,r_c')$, where $r_i,r_i'$ are the two ends of
$\widehat R_i$, and the corner following $r_i$ (in the positive direction) belongs to
$E_i$. For $c=1$ both corners at $\infty$ lie between $r_1$ and $r_1'$, and this
convention singles out the one that belongs to $E_1$.

\emph{A model.} Let $\theta_k=2\pi k/c$ and $\sigma(\theta)=|\sin(c\theta/2)|$. Then
$\sigma$ is continuous, vanishes exactly at the angles $\theta_k$, and is positive
elsewhere. Let $T=\{re^{i\theta}:0\le r\le\sigma(\theta)\}\subseteq\R^2$. Its frontier
$Y_0=\{\sigma(\theta)e^{i\theta}\}$ is a finite plane graph with the single vertex $0$
and $c$ loops $L_k=\{\sigma(\theta)e^{i\theta}:\theta_{k-1}\le\theta\le\theta_k\}$.
The faces of $Y_0$ in $S^2$ are the $c$ ``petals'' $P_k=\{re^{i\theta}:0<r<\sigma(\theta),
\ \theta_{k-1}<\theta<\theta_k\}$ and $S^2\setminus T$. The two ends of $L_k$ are
consecutive at $0$, with $P_k$ between them. So $Y$ and $Y_0$ have the same rotation
system, up to relabelling and orientation. Moreover, in both embeddings the face $E_i$, respectively $P_i$, occupies the corner
following the first end of the $i$-th loop (after choosing orientations
accordingly).

An embedding of a connected finite graph in $S^2$ is determined, up to a homeomorphism
of $S^2$, by its rotation system~\cite[Section~3.2]{MoharThomassen}. Hence there is a
homeomorphism $h$ of $S^2$, possibly composed with a reflection, with the following
properties: $h(\infty)=0$, $h(\widehat R_i)=L_i$ (after renumbering the $R_i$),
$h(E_i)=P_i$, and $h(U)=S^2\setminus T$. Consequently
\[
h(\Pi)=h\bigl(S^2\setminus(\textstyle\bigcup_iE_i\cup\{\infty\})\bigr)
=M:=\{re^{i\theta}:r>0,\ r\ge\sigma(\theta)\}\cup\{\infty\}.
\]

\emph{The map to the disc.} Let $p_k=e^{i\theta_k}$. Define $F:M\to\overline{\mathbb
D}\setminus\{p_1,\dots,p_c\}$ by
\[
F(re^{i\theta})=\frac{1+\sigma(\theta)}{1+r}\,e^{i\theta},\qquad F(\infty)=0.
\]
For fixed $\theta$, the map $r\mapsto(1+\sigma(\theta))/(1+r)$ is a decreasing
bijection from $[\sigma(\theta),\infty)$ onto $(0,1]$ when $\sigma(\theta)>0$, and from
$(0,\infty)$ onto $(0,1)$ when $\sigma(\theta)=0$. So $F$ is a bijection. Its inverse
is
\[
\rho e^{i\theta}\mapsto\Bigl(\frac{1+\sigma(\theta)}{\rho}-1\Bigr)e^{i\theta},\qquad
0\mapsto\infty.
\]
Both maps are continuous, so $F$ is a homeomorphism. The inverse extends continuously
to $\overline{\mathbb D}$ by $p_k\mapsto0$: as $\rho e^{i\theta}\to p_k$, the modulus
$(1+\sigma(\theta))/\rho-1$ tends to $\sigma(\theta_k)=0$. Moreover, $F$ maps
$L_k\setminus\{0\}$ onto the open arc of $\partial\mathbb D$ between $p_{k-1}$ and
$p_k$. Put $\Phi=F\circ h|_\Pi$ and $\overline\Phi=h^{-1}\circ\overline{F^{-1}}$, and
shift the indices of the punctures by one.
\end{proof}

We call $p_1,\dots,p_c$ the \emph{punctures}. A set $Q\subseteq\Pi$ is \emph{near
$p_j$} if $Q=\Phi^{-1}(V\setminus\{p_j\})$ for an open neighbourhood $V$ of $p_j$ in
$\overline{\mathbb D}$. Let $Q\subseteq\Pi$ be a set such that the closure of
$\Phi(Q)$ in $\overline{\mathbb D}$ is disjoint from all punctures. Then
$\overline\Phi$ maps this closure to a compact subset of $\Pi\cup\{\infty\}$ not
containing $\infty$. So $Q$ is bounded in $\R^2$, and it meets only finitely many
faces.

\subsection{Reductions}

\begin{lemma}\label{lem:reductions}
\begin{enumerate}[(a)]
\item Let $G$ be a bridgeless graph. If every block of $G$ has a CDC, then so does $G$.
If $G$ is locally finite and connected, then every block of $G$ has at most as many
ends as $G$. If $G$ has a $2$-basis, then so does every block.
\item Let $G$ be an infinite $2$-connected plane graph without EAPs. Then there is an
infinite $2$-connected cubic plane graph $G'$ without EAPs with the following
properties: $\partial G'$ has as many components as $\bd$; $G'$ has as many ends as
$G$; and every CDC of $G'$ induces a CDC of $G$. If a cycle $Z$ of $G$ contains no
vertex of degree $\ge4$, then the induced CDC contains $Z$ whenever the CDC of $G'$
contains the corresponding cycle of $G'$.
\end{enumerate}
\end{lemma}

\begin{proof}
(a) The edge sets of the blocks partition $E(G)$, and every circuit lies in one block.
In a bridgeless graph no block consists of a single non-loop edge. So the union of
CDCs of the blocks is a CDC of $G$.

For ends, let $B$ be a block, $S$ a finite set of vertices, and $K_1,K_2$ distinct
infinite components of $B-S$. Suppose some path $P$ in $G-S$ joined them. Then $P$
contains a subpath that has both ends in $B$, at least one edge not in $B$, and no
inner vertex in $B$. Its ends are distinct, since $P$ is a path. So $B$ together with
this subpath is $2$-connected, contradicting the maximality of $B$. Hence distinct
infinite components of $B-S$ lie in distinct components of $G-S$.

If $\mathcal B$ is a $2$-basis of $G$, then
$\{Z\cap E(B):Z\in\mathcal B\}\setminus\{\emptyset\}$ is a $2$-basis of $B$. Indeed,
every cycle of $G$ is an edge-disjoint union of circuits, each lying in one block, so
$Z\cap E(B)$ is a cycle. Intersecting a representation $C=\sum Z_k$ of a cycle $C$ of
$B$ with $E(B)$ gives a representation of $C$.

(b) First suppress every vertex of degree $2$, i.e.\ replace its two incident edges by
one edge. In a $2$-connected graph, a vertex of degree $2$ has two distinct
neighbours. Every maximal path of degree-$2$ vertices is finite, since otherwise
deleting its first vertex would disconnect $G$. So the result is a $2$-connected
plane graph without EAPs, possibly with parallel edges but without loops.

Next, for every vertex $v$ of degree $k\ge4$ choose a star disc $D_v$ at $v$ of
diameter less than $1$. By Lemma~\ref{lem:lf} the discs can be chosen pairwise
disjoint and so that each meets only $v$ and the edges at $v$. Let $a_1,\dots,a_k$ be
the points where the edges at $v$ meet $\partial D_v$, in the order of the rotation.
Delete the part of $G$ in the interior of $D_v$. Add new vertices $w_i$ at the points
$a_i$, and join $w_i$ to $w_{i+1}$ (indices modulo $k$) by the arc of $\partial D_v$
between them. The resulting plane graph $G'$ is cubic and $2$-connected, and it has no
EAPs, since every compact set meets only finitely many discs $D_v$.

Every corner at $v$ becomes the corner of exactly one new edge $w_iw_{i+1}$: the side
of that edge outside $D_v$ lies in the component of $\R^2\setminus G$ containing the
corner. By Lemma~\ref{lem:faces}(d), $v$ has at most one outer corner. So the edges of
$\partial G'$ are those of $\bd$ together with, for every vertex $v\in\bd$ of degree
$\ge4$, the single new edge at its outer corner. That new edge joins the two edges of
$\bd$ at $v$. Hence the components of $\partial G'$ correspond bijectively to those of
$\bd$.

The number of ends is unchanged. Indeed, $G'$ arises from $G$ by subdividing and
contracting edges, where every contracted vertex set (a path of suppressed vertices,
or a new cycle $w_1\cdots w_k$) is finite and connected, and every finite vertex set
meets only finitely many of them. For a finite set $S$, the infinite components of
$G-S$ therefore correspond to those of $G'-S'$, where $S'$ is the finite set of
vertices of $G'$ coming from vertices of $S$, and conversely.

Let $Z$ be a cycle of $G'$ and let $\overline Z$ be obtained by contracting the edges
of the new cycles $w_1\cdots w_k$. At a contracted vertex $v$, the number of edges of
$\overline Z$ at $v$ equals $\sum_i\deg_Z(w_i)-2|E(Z)\cap\{w_1w_2,\dots,w_kw_1\}|$,
which is even. So $\overline Z$ is a cycle of the suppressed graph, possibly empty.
The edges of $G'$ outside the new cycles correspond bijectively to the edges of the
suppressed graph. Hence, after discarding empty images, a CDC of $G'$ induces a CDC
of the suppressed graph, and subdividing edges again gives a CDC of $G$. A cycle
$Z$ of $G$ through no vertex of degree $\ge4$ is unaffected by the construction,
apart from the suppression of degree-$2$ vertices.
\end{proof}

%==========================================================================
\section{Cycle double covers as face labellings}\label{sec:labels}

In this section $G$ is a plane graph with the following property:
\begin{itemize}
\item[(F)] every face $f$ contains only finitely many edges, and these edges form a
cycle, the \emph{facial cycle} of $f$ (also denoted by $f$); every edge lies in one or
two faces, and in two distinct faces if it lies in two.
\end{itemize}
In this section, $\bd$ denotes the union of the edges that lie in exactly one face.
Property (F) holds in particular in the following two cases.
\begin{itemize}
\item $G$ is an infinite $2$-connected plane graph without EAPs. Here the facial
cycles are circuits, and by Lemma~\ref{lem:faces}(b) the definition of $\bd$ agrees
with the one in Section~\ref{sec:intro}.
\item $G$ is a finite bridgeless plane graph, with the unbounded component counted as a
face. Then the edges lying in a given face form a cycle, since $G$ is bridgeless and so
no face lies on both sides of an edge. Every edge lies in two faces, and
$\bd=\emptyset$.
\end{itemize}
Some condition of this kind is needed. With a vertex accumulation point, a bounded
component of $\R^2\setminus G$ can be bordered in $G$ by a path, so its ``facial
cycle'' is not a cycle. For a set $I$ we write $\fin I$ for the set of finite subsets
of $I$.

\begin{proposition}\label{prop:labels}
Let $\lambda:\F\to\fin I$ satisfy
\begin{enumerate}[label=\textup{(L\arabic*)}]
\item $|\lambda(f)\sd\lambda(f')|=2$ whenever $f\ne f'$ share an edge;
\item $|\lambda(f)|=2$ whenever $f$ contains an edge of $\bd$;
\item every $i\in I$ belongs to $\lambda(f)$ for only finitely many faces $f$.
\end{enumerate}
For $i\in I$ put $Z_i=\sum_{f:\,i\in\lambda(f)}f$. Then
$\{Z_i:i\in I,\ Z_i\ne\emptyset\}$ is a CDC of $G$.

Conversely, let $G$ be infinite, $2$-connected and without EAPs, with
$\bd\ne\emptyset$. Then every CDC of $G$ arises in this way from a
unique such labelling.
\end{proposition}

\begin{proof}
By (L3), each $Z_i$ is a finite sum of facial cycles and hence a cycle. Let $e$ be an
edge. If $e$ lies in two faces $f\ne f'$, then $e\in Z_i$ if and only if exactly one
of $f,f'$ occurs in the sum, i.e.\ if and only if $i\in\lambda(f)\sd\lambda(f')$.
By (L1) this happens for exactly two indices. If $e$ lies in a single face $f$, then
$e\subseteq\bd$, and $e\in Z_i$ if and only if $i\in\lambda(f)$. By (L2) this again
happens for exactly two indices.

For the converse, let $(Z_i)_{i\in I}$ be a CDC. By Lemma~\ref{lem:faces}(c), write
$Z_i=\sum_{f\in\mathcal D_i}f$ with a unique finite $\mathcal D_i$, and put
$\lambda(f)=\{i:f\in\mathcal D_i\}$. The computation above, read backwards, gives
(L1) and (L2), and (L3) holds because each $\mathcal D_i$ is finite. It remains to see
that $\lambda(f)$ is finite. For a boundary face $b$ this follows from (L2). For an
arbitrary face $f$, join $f$ to a boundary face by a path (Lemma~\ref{lem:faces}(e)) $f=f_0,f_1,\dots,f_m$ in the
face adjacency graph. Then $\lambda(f)\subseteq\lambda(f_m)\cup\bigcup_{k<m}
\bigl(\lambda(f_k)\sd\lambda(f_{k+1})\bigr)$, which is finite by (L1).
\end{proof}

\begin{remark}\label{rem:labels}
\begin{enumerate}[(a)]
\item By (L1) all sets $\lambda(f)$ in one component of the face adjacency graph have
sizes of the same parity. In a component containing a boundary face, these sizes are
even by (L2).
\item Add one vertex $o$ to the face adjacency graph, adjacent to all boundary faces,
and put $\lambda(o)=\emptyset$. Then (L2) becomes a case of (L1). A CDC is thus a graph
homomorphism from this extended face adjacency graph to the graph on $\fin I$ in which
two sets are adjacent when their symmetric difference has size two. This homomorphism
must send $o$ to $\emptyset$ and use every element of $I$ only finitely often.
\item Let $c$ be a proper $4$-colouring of the faces of a finite bridgeless plane graph
with colours $\{0,1,2,3\}$. Put $\lambda(f)=\emptyset,\{y,z\},\{x,z\},\{x,y\}$ according
as $c(f)=0,1,2,3$. This satisfies (L1)--(L3) and yields the $3$-CDC
$\{Z_x,Z_y,Z_z\}$ associated with the nowhere-zero $\Z_2^2$-flow. For an infinite graph with
$\bd\ne\emptyset$ the same formula violates (L3), and it also violates (L2) on boundary
faces of colour~$0$. This is exactly why the Four Colour Theorem alone does
not give finite cycle double covers of infinite plane graphs.
\end{enumerate}
\end{remark}

Most of our labellings arise from a partition into finite \emph{rooms}.

\begin{lemma}\label{lem:rooms}
Let $X\subseteq\F$. Let $(R_\alpha)_{\alpha\in A}$ be pairwise disjoint finite sets of
faces, some of which may be empty, with $\bigcup_\alpha R_\alpha=\F\setminus X$. Assume
that faces in different sets $R_\alpha$ are never adjacent. Let
$\mu:X\to\{\emptyset\}\cup[A]^2$ satisfy:
\begin{enumerate}[label=\textup{(R\arabic*)}]
\item if $\mu(g)\ne\emptyset$, then $\alpha\in\mu(g)$ for every $\alpha$ such that
$R_\alpha$ contains a face adjacent to $g$;
\item $\mu(g)\ne\emptyset$ whenever $g$ contains an edge of $\bd$;
\item $|\mu(g)\sd\mu(g')|=2$ whenever $g,g'\in X$ are adjacent;
\item every $\alpha\in A$ lies in $\mu(g)$ for only finitely many $g\in X$.
\end{enumerate}
Then $G$ has a CDC consisting of the facial cycles of the faces in $\F\setminus X$
together with the cycles
\[
Z_\alpha=\sum_{f\in R_\alpha}f\;+\sum_{g\in X:\ \alpha\in\mu(g)}g\qquad(\alpha\in A,\
Z_\alpha\ne\emptyset).
\]
\end{lemma}

\begin{proof}
Take the index set $I=A\sqcup(\F\setminus X)$. Put $\lambda(f)=\{\alpha,f\}$ for
$f\in R_\alpha$ and $\lambda(g)=\mu(g)$ for $g\in X$. We check (L1)--(L3).

For (L1), consider adjacent faces.
\begin{itemize}
\item If $f,f'\in R_\alpha$, then $\lambda(f)\sd\lambda(f')=\{f,f'\}$.
\item If $f\in R_\alpha$ and $g\in X$, and $\mu(g)=\emptyset$, the symmetric difference
is $\{\alpha,f\}$.
\item If $f\in R_\alpha$, $g\in X$ and $\mu(g)\ne\emptyset$, then $\alpha\in\mu(g)$ by
(R1), and the symmetric difference is $\{f\}\cup(\mu(g)\setminus\{\alpha\})$.
\item Faces of different rooms are not adjacent.
\item Adjacent faces of $X$ are handled by (R3).
\end{itemize}
(L2) follows from $|\{\alpha,f\}|=2$ and (R2). (L3) holds because each room is finite
and by (R4). The cycles $Z_i$ of Proposition~\ref{prop:labels} are the facial cycles of
the faces $f\notin X$ (for $i=f$) and the cycles $Z_\alpha$.
\end{proof}

\begin{example}\label{ex:ladder}
Let $G$ be the double ladder of Figure~\ref{fig:ladder}, with square faces $s_i$,
$i\in\Z$, all of which are boundary faces. Take $X=\{s_{2i}:i\in\Z\}$, rooms
$R_i=\{s_{2i+1}\}$, and $\mu(s_{2i})=\{i-1,i\}$. Conditions (R1)--(R4) hold. The resulting
CDC consists of the squares $s_{2i+1}$ and the $8$-circuits
$Z_i=s_{2i}+s_{2i+1}+s_{2i+2}$.
\end{example}

\begin{example}\label{ex:fan}
Property (F) does not require the absence of EAPs. Let $G$ be the infinite fan: a
vertex $v$ joined to all vertices $x_i$, $i\in\Z$, of a double ray
$\cdots x_{-1}x_0x_1\cdots$. Draw it with $x_i=(i,0)$, $v=(0,-1)$ and straight edges.
This drawing is not a closed subset of the plane, since the edges $vx_i$ accumulate on
the line $y=-1$. Nevertheless the bounded components of $\R^2\setminus G$ are exactly
the open triangles, so the faces are the triangles $T_i=vx_ix_{i+1}$ and (F) holds.
The boundary $\bd$ is the double ray. The labelling $\lambda(T_i)=\{i,i+1\}$
satisfies (L1)--(L3). The corresponding CDC consists of the quadrilaterals
$Z_i=T_{i-1}+T_i=vx_{i-1}x_ix_{i+1}$.
\end{example}

Finally we record a finite statement that we use for Theorem~\ref{thm:C}. It is a form of
the strong cycle double cover property for planar graphs; compare
Fleischner~\cite{Fleischner86}. Here we derive it from the Four Colour
Theorem~\cite{AH77,RSST97}.

\begin{lemma}\label{lem:finitestrong}
Let $\Gamma$ be a finite connected bridgeless plane graph, $o$ one of its faces, and
$\mathcal S$ a finite family of pairwise edge-disjoint nonempty cycles of $\Gamma$. For
$Z\in\mathcal S$ let $\mathcal D_Z$ be the unique set of faces not containing $o$ with
$Z=\sum_{f\in\mathcal D_Z}f$. Then there is a labelling $\lambda$ of the faces of
$\Gamma$ satisfying (L1) and (L3) with $\lambda(o)=\emptyset$, and indices $i_Z$
($Z\in\mathcal S$) such that $i_Z\in\lambda(f)$ if and only if $f\in\mathcal D_Z$. In
particular, $\Gamma$ has a CDC containing every member of $\mathcal S$.
\end{lemma}

\begin{proof}
The facial cycles of a finite connected plane graph generate its cycle space, and by
Euler's formula the only relation among them is that their total sum is zero. This
gives existence and uniqueness of $\mathcal D_Z$.

Since $\Gamma$ is bridgeless, its dual has no loops. By the Four Colour Theorem the faces
have a proper colouring $c$ with colours $0,1,2,3$, and we may assume $c(o)=0$. Let $x,y,z$
be new indices and define two tables:
\begin{align*}
&E(0)=\emptyset,&&E(1)=\{y,z\},&&E(2)=\{x,z\},&&E(3)=\{x,y\},\\
&O(0)=\{x,y,z\},&&O(1)=\{x\},&&O(2)=\{y\},&&O(3)=\{z\}.
\end{align*}
One checks that $|E(a)\sd E(b)|=|O(a)\sd O(b)|=2$ and $|E(a)\sd O(b)|=1$ for all
$a\ne b$. (For $a=b$ the last value is $3$, but this case does not arise below, since
adjacent faces have different colours.) For a face $f$, let $d(f)$ be the number of $Z\in\mathcal S$ with
$f\in\mathcal D_Z$, and put
\[
\lambda(f)=\{i_Z:f\in\mathcal D_Z\}\cup
\begin{cases}E(c(f))&\text{if $d(f)$ is even},\\ O(c(f))&\text{if $d(f)$ is odd.}\end{cases}
\]
Then $\lambda(o)=\emptyset$.

Let $f\ne g$ share the edge $e$. The sets $\{i_Z:f\in\mathcal D_Z\}$ and
$\{i_Z:g\in\mathcal D_Z\}$ differ exactly in the indices $i_Z$ with $e\in Z$. Since the
members of $\mathcal S$ are edge-disjoint, there is at most one such index. If there
is none, then $d(f)=d(g)$, both faces use the same table, and $c(f)\ne c(g)$, so
$|\lambda(f)\sd\lambda(g)|=2$. If there is one, then $d(f)$ and $d(g)$ have different
parity, and $|\lambda(f)\sd\lambda(g)|=1+1=2$. So (L1) holds, and (L3) is trivial
because $\Gamma$ is finite. Since $\Gamma$ is finite and every edge lies in two faces
of $\Gamma$, condition (L2) is void. By Proposition~\ref{prop:labels},
$\{Z_i\}$ is a CDC, and $Z_{i_Z}=\sum_{f\in\mathcal D_Z}f=Z$.
\end{proof}

%==========================================================================
\section{Walls and rooms}\label{sec:walls}

Throughout this section $G$ satisfies:
\begin{itemize}
\item[$(\star)$] $G$ is an infinite $2$-connected cubic plane graph without EAPs, and $\bd$
has exactly $c$ components $R_1,\dots,R_c$, where $1\le c<\infty$.
\end{itemize}
We fix $\Phi$, the punctures $p_1,\dots,p_c$ and the arcs $A_1,\dots,A_c$ as in
Lemma~\ref{lem:model}, with $\Phi(R_j)=A_j$. Thus the puncture $p_j$ lies between the
arcs $A_{j-1}$ and $A_j$, indices modulo $c$. When $c=1$ there is a single arc
$A_1=\partial\mathbb D\setminus\{p_1\}$.

\subsection{Crosscuts}

\begin{definition}
A \emph{crosscut} is a path $\gamma$ in $G$ with at least one edge, whose two ends $z,z'$
are distinct vertices of $\bd$, and whose inner vertices and edges are not contained in
$\bd$. The \emph{wall} of $\gamma$ is the finite set $W(\gamma)$ of faces that meet
$\gamma$.
\end{definition}

\begin{lemma}\label{lem:sides}
Let $\gamma$ be a crosscut with ends $z,z'$.
\begin{enumerate}[(a)]
\item $\Pi\setminus\gamma$ has exactly two components. The two arcs of
$\partial\mathbb D\setminus\{\Phi(z),\Phi(z')\}$ lie in the closures of the images of
different components, and $\gamma$ lies in the closure of each component.
\item The interior of every face lies in one of the two components; we say the face
lies on that \emph{side} of $\gamma$. Every connected subset of $\Pi\setminus\gamma$
lies in one component.
\item Two faces sharing an edge not contained in $\gamma$ lie on the same side.
\end{enumerate}
\end{lemma}

\begin{proof}
$\Phi(\gamma)$ is an arc in $\overline{\mathbb D}$ meeting $\partial\mathbb D$ exactly in
its endpoints. By the $\theta$-curve theorem (see~\cite[Section~2.1]{MoharThomassen}),
it separates $\overline{\mathbb D}$ into two components, each containing one of the two
boundary arcs and each having $\Phi(\gamma)$ in its closure. Removing the punctures,
which lie on the boundary circle, does not disconnect them. This proves (a). For (b),
note that face interiors are connected and disjoint from $G\supseteq\gamma$. For (c),
let $x$ be an inner point of the shared edge. Then $x\in\operatorname{int}\Pi\setminus
\gamma$, and a small disc around $x$ avoiding $\gamma$ meets the interiors of both faces.
\end{proof}

A crosscut $\gamma$ is \emph{at $p_j$} if the arc of $\partial\mathbb D$ between the images
of its ends that contains $p_j$ contains no other puncture. In that case the component
of $\Pi\setminus\gamma$ whose image has $p_j$ in its closure is the \emph{outer side}
$O(\gamma)$, and the other component is the \emph{inner side} $I(\gamma)$. A small
neighbourhood of $p_j$ meets only the outer side, and a small neighbourhood of any other
puncture meets only the inner side. Consequently, if $\gamma$ is at $p_j$, then $O(\gamma)$
contains a set near $p_j$, and $I(\gamma)$ contains a set near $p_i$ for every $i\ne j$.
If $c=1$, every crosscut is at $p_1$ and $I(\gamma)$ is bounded.

\begin{lemma}[Labelling a wall]\label{lem:walllabel}
Let $\gamma$ be a crosscut at some puncture, and let $\alpha,\beta,\pi,\rho$ be distinct
symbols. Then there is a map $\mu$ assigning to each face of $W(\gamma)$ either $\emptyset$ or a
two-element subset of $\{\alpha,\beta,\pi,\rho\}$ other than $\{\pi,\rho\}$, such that:
\begin{enumerate}[(i)]
\item if $\mu(g)\ne\emptyset$, then $\alpha\in\mu(g)$ when $g$ lies on the inner side, and
$\beta\in\mu(g)$ when $g$ lies on the outer side;
\item $\mu(g)\ne\emptyset$ if $g$ contains an edge of $\bd$;
\item $|\mu(g)\sd\mu(g')|=2$ for all adjacent $g,g'\in W(\gamma)$.
\end{enumerate}
\end{lemma}

\begin{proof}
Let $\Gamma$ be the finite plane graph formed by the facial cycles of the faces in
$W(\gamma)$. These faces are bounded faces of $\Gamma$. Every outer region of $G$ is
unbounded, connected and disjoint from $\Gamma$, so it lies in the unbounded face
$\Gamma_\infty$ of $\Gamma$. Let $\mathcal H$ be the graph with vertex set
$W(\gamma)\cup\{o\}$. Two faces of $W(\gamma)$ are joined in $\mathcal H$ if they are
adjacent, and $o$ is joined to every face of $W(\gamma)$ that contains an edge of $\bd$.
Identifying $o$ with $\Gamma_\infty$, $\mathcal H$ is a subgraph of the dual of
$\Gamma$. It has no loops, because no face of $G$ is adjacent to itself and no face of
$W(\gamma)$ equals $\Gamma_\infty$. By the Four Colour Theorem~\cite{AH77,RSST97},
$\mathcal H$ has a proper colouring $\kappa$ with colours $0,1,2,3$ and $\kappa(o)=0$.
Put
\[
\mu(g)=\begin{cases}
\emptyset,\ \{\alpha,\beta\},\ \{\alpha,\pi\},\ \{\alpha,\rho\} & \text{if $g$ is on the inner side},\\
\emptyset,\ \{\alpha,\beta\},\ \{\beta,\rho\},\ \{\beta,\pi\} & \text{if $g$ is on the outer side},
\end{cases}
\]
according as $\kappa(g)=0,1,2,3$. Then (i) is clear, and (ii) holds since faces containing
an edge of $\bd$ are adjacent to $o$ in $\mathcal H$. For (iii), adjacent faces get
different colours. Any two of the five nonempty labels coming from different colours
share exactly one element: the pairs with colours $2$ and $3$ are $\{\alpha,\pi\}$ or
$\{\beta,\rho\}$ against $\{\alpha,\rho\}$ or $\{\beta,\pi\}$, and $\{\alpha,\beta\}$
meets each of the other four labels in one element. An empty label against a nonempty
one also gives a symmetric difference of size $2$.
\end{proof}

\subsection{Wall systems}

\begin{definition}\label{def:system}
A \emph{wall system} for $G$ is a family of crosscuts $\gamma_{j,k}$, $1\le j\le c$,
$k\ge1$, with $\gamma_{j,k}$ at $p_j$. Write $W_{j,k}=W(\gamma_{j,k})$,
$O_{j,k}=O(\gamma_{j,k})$ and $I_{j,k}=I(\gamma_{j,k})$. The family must satisfy:
\begin{enumerate}[label=\textup{(S\arabic*)}]
\item the walls $W_{j,k}$ are pairwise disjoint, and faces of different walls are never
adjacent;
\item for $(i,l)\ne(j,k)$, every face of $W_{j,k}$ lies in $O_{i,l}$ if $i=j$ and $l<k$,
and in $I_{i,l}$ otherwise. Moreover $O_{j,k+1}\subseteq O_{j,k}$, and $O_{i,1}\cap
O_{j,1}=\emptyset$ for $i\ne j$;
\item every face lies in $I_{j,k}$ for all $j$, for some $k$.
\end{enumerate}
The \emph{rooms} of the system are the following sets of faces not belonging to any wall:
$R_0$ consists of those lying in $I_{j,1}$ for all $j$, and $R_{j,k}$ ($k\ge1$) consists
of those lying in $O_{j,k}\cap I_{j,k+1}$.
\end{definition}

\begin{theorem}\label{thm:wallsystem}
If $G$ satisfies $(\star)$ and has a wall system, then $G$ has a CDC. It consists of the
facial cycles of all faces not in walls, and of finitely many cycles for each room and
each wall.
\end{theorem}

\begin{proof}
We verify the hypotheses of Lemma~\ref{lem:rooms} with $X=\bigcup W_{j,k}$.

\emph{The rooms partition $\F\setminus X$.} Let $f\notin X$. If $f\in I_{j,1}$ for all
$j$, then $f\in R_0$. Otherwise $f\in O_{j,1}$ for exactly one $j$, by (S2). By (S3) and
monotonicity, $\{k:f\in O_{j,k}\}=\{1,\dots,K\}$ for some finite $K$, and then
$f\in R_{j,K}$ and in no other room.

\emph{The rooms are finite.} Every point of $\bigcap_jI_{j,1}$ is far from all punctures,
since a neighbourhood of $p_j$ lies in $O_{j,1}$. So this set is bounded and meets only
finitely many faces. Similarly, $O_{j,k}\cap I_{j,k+1}$ avoids a neighbourhood of $p_j$
(contained in $O_{j,k+1}$) and neighbourhoods of the $p_i$, $i\ne j$ (contained in
$I_{j,k}$).

\emph{Faces of different rooms are not adjacent.} If $f,f'\notin X$ share an edge $e$, then
$e$ is not contained in any crosscut, because edges of crosscuts lie only in wall faces.
So $f$ and $f'$ lie on the same side of every crosscut by Lemma~\ref{lem:sides}(c), and
hence in the same room.

\emph{Labelling the walls.} Fix $(j,k)$ and put $\alpha=R_{j,k-1}$ if $k\ge2$,
$\alpha=R_0$ if $k=1$, and $\beta=R_{j,k}$. Let $\pi=\pi_{j,k}$ and $\rho=\rho_{j,k}$ be
new symbols, regarded as additional empty rooms. Let $\mu$ on $W_{j,k}$ be given by
Lemma~\ref{lem:walllabel}. We check (R1). Let $f\notin X$ be adjacent to $g\in W_{j,k}$
along an edge $e$. Then $e$ is not contained in any crosscut: not in $\gamma_{j,k}$,
since $f$ does not meet $\gamma_{j,k}$, and not in any other crosscut, since $g$ would
then belong to two walls. Hence $f$ lies on the same side as $g$ of every crosscut. By
(S2), $g$ lies in $I_{i,l}$ for $i\ne j$, in $O_{j,l}$ for $l<k$, and in $I_{j,l}$ for
$l>k$. Consequently:
\begin{itemize}
\item if $g$ is on the inner side of $\gamma_{j,k}$, then $f$ lies in the room $\alpha$;
\item if $g$ is on the outer side, then $f\in O_{j,k}\cap I_{j,k+1}$, so $f$ lies in
$\beta$.
\end{itemize}
By Lemma~\ref{lem:walllabel}(i), every nonempty $\mu(g)$ contains the room adjacent to
$g$, which is (R1). (R2) is Lemma~\ref{lem:walllabel}(ii). (R3) holds within a wall by
Lemma~\ref{lem:walllabel}(iii), and faces of different walls are not adjacent by (S1).
For (R4), the room $R_0$ occurs only in labels on the $c$ walls $W_{j,1}$, the room
$R_{j,k}$ only on $W_{j,k}$ and $W_{j,k+1}$, and $\pi_{j,k},\rho_{j,k}$ only on $W_{j,k}$.
All of these walls are finite. Lemma~\ref{lem:rooms} now gives the CDC.
\end{proof}

\subsection{Existence of wall systems}

\begin{lemma}[Crosscut lemma]\label{lem:crosscut}
Let $G$ satisfy $(\star)$. Let $\mathcal H$ be a finite connected set of faces that
contains, for every $i$, a face containing an edge of $R_i$. Then for every $j$ there is
a crosscut $\gamma$ at $p_j$ such that:
\begin{enumerate}[(i)]
\item $\gamma$ is disjoint from $\bigcup N[\mathcal H]$; hence no face of $W(\gamma)$
belongs to $\mathcal H$ or is adjacent to a face of $\mathcal H$;
\item every face of $N[\mathcal H]$ lies on the inner side $I(\gamma)$;
\item $O(\gamma)\cup\bigcup W(\gamma)$ is a connected subset of
$\Pi\setminus\bigcup\mathcal H$ and contains a set near $p_j$.
\end{enumerate}
\end{lemma}

\begin{proof}
Put $\mathcal N=N[\mathcal H]$, $\mathcal N_2=N[\mathcal N]$, $K=\bigcup\mathcal H$ and
$M=\bigcup\mathcal N_2$. All of these are finite or compact, and $\mathcal N$ is
connected. For each $i$ fix a point $q_i$ in the interior of an edge of $R_i$ that lies
in a face of $\mathcal H$. If $c=1$, there is just one point $q=q_1$. Let $J$ be the
open arc of $\partial\mathbb D$ from $\Phi(q_{j-1})$ to $\Phi(q_j)$ that contains $p_j$;
if $c=1$, let $J=\partial\mathbb D\setminus\{\Phi(q)\}$. Then $J\setminus\{p_j\}$ consists
of an arc $X\subseteq A_{j-1}$ ending at $p_j$ and an arc $Y\subseteq A_j$ starting at
$p_j$.

Choose an open half-disc $V$ around $p_j$ in $\overline{\mathbb D}$ with
$V\cap\partial\mathbb D\subseteq J$ and $\Phi^{-1}(V)\cap M=\emptyset$. Let $\Omega$ be
the component of $\Pi\setminus M$ containing the connected set $\Phi^{-1}(V\setminus\{p_j\})$.
Let $\mathcal Y$ be the set of faces whose interiors lie in $\Omega$. Let $G_{\mathcal Y}$
be the union of the facial cycles of the faces in $\mathcal Y$.

\emph{Step 1: $\mathcal Y$ is connected and $G_{\mathcal Y}\cap\bigcup\mathcal N=\emptyset$.}
A face not in $\mathcal N_2$ has its interior disjoint from $M$, so its interior lies in a
single component of $\Pi\setminus M$. Let $f,g\in\mathcal Y$. Join interior points of $f$
and $g$ by a polygonal path in the open set $\Omega\cap\operatorname{int}\Pi$. This set
is connected: $\Pi$ is a $2$-manifold with boundary $\bd$ (Lemma~\ref{lem:model}), and
removing boundary points from a connected open subset of a $2$-manifold with boundary
does not disconnect it.
We may assume it avoids vertices and crosses edges transversally, finitely often. At
each crossing of an edge $e$, both faces containing $e$ have interior points in $\Omega$,
so they belong to $\mathcal Y$ and are adjacent. Hence $\mathcal Y$ is connected, and so
is $G_{\mathcal Y}$. If a face $f\in\mathcal Y$ met a face of $\mathcal N$, the two faces
would be adjacent or equal by Lemma~\ref{lem:cubic}(a), so $f\in\mathcal N_2$. Its
interior would then lie in $M$, which is impossible.

\emph{Step 2: every vertex $z$ of $\bd$ in $G_{\mathcal Y}$ has $\Phi(z)\in X\cup Y$.}
For $c=1$ this only says $z\ne q$, which holds because $q\in K$. Let $c\ge2$. The set
$\Phi(K)$ is a continuum containing $\Phi(q_{j-1})$ and $\Phi(q_j)$. Hence no component $C$
of $\overline{\mathbb D}\setminus\Phi(K)$ meets both open arcs of
$\partial\mathbb D\setminus\{\Phi(q_{j-1}),\Phi(q_j)\}$. Otherwise an arc in $C$ joining
them, with interior in the open disc, would separate $\Phi(q_{j-1})$ from $\Phi(q_j)$ in
$\overline{\mathbb D}$ by the $\theta$-curve theorem, contradicting the connectedness of
$\Phi(K)$. Now let $z$ lie on a face $f\in\mathcal Y$. By Step~1, $f$ does not meet
$K$. The connected set $\Phi(f\cup\Omega)$ avoids $\Phi(K)$ and contains points of $V$, so
it lies in the component $C$ of $\overline{\mathbb D}\setminus\Phi(K)$ that meets $J$
near $p_j$. Hence $C\cap\partial\mathbb D\subseteq J$, and $\Phi(z)\in J\setminus\{p_j\}$.

\emph{Step 3: construction of $\gamma$.} Infinitely many edges of $R_{j-1}$ and of $R_j$
have images in $V$. The faces containing them have interior points in $\Phi^{-1}(V)$, so
they lie in $\mathcal Y$. Choose vertices $s,t$ of $\bd$ in $G_{\mathcal Y}$ with
$\Phi(s)\in X\cap V$ and $\Phi(t)\in Y\cap V$, and a path $P$ in $G_{\mathcal Y}$ from $s$
to $t$. Let $s=z_0,z_1,\dots,z_m=t$ be the vertices of $\bd$ on $P$, in order. By Step~2
each $\Phi(z_l)$ lies in $X\cup Y$, so there is an $l$ with $\Phi(z_l)\in X$ and
$\Phi(z_{l+1})\in Y$. Let $\gamma$ be the subpath of $P$ from $z_l$ to $z_{l+1}$. It has
at least one edge, and no inner vertex in $\bd$.

No edge of $\gamma$ lies in $\bd$. Indeed, such an edge would have both ends on $\bd$,
so $\gamma$ would be a single edge of $\bd$ joining $z_l$ to $z_{l+1}$. If $c\ge2$, these
vertices lie on different components $R_{j-1}\ne R_j$. If $c=1$, the image of that edge
is the subarc of $A_1$ between $\Phi(z_l)$ and $\Phi(z_{l+1})$ avoiding $p_1$, which
contains $\Phi(q)$. Then the edge lies in a face of $\mathcal H$, and its ends lie in
$K\subseteq\bigcup\mathcal N$, contradicting Step~1.

So $\gamma$ is a crosscut. The arc between its ends through $p_j$ is contained in $J$,
which contains no other puncture, so $\gamma$ is at $p_j$.

\emph{Step 4: properties (i)--(iii).} (i) holds because $\gamma\subseteq G_{\mathcal Y}$ and
by Step~1. A face meeting $\gamma$ and belonging to $\mathcal N$ would contradict this.
For (ii), $\mathcal N$ is connected and none of its faces meets $\gamma$. By
Lemma~\ref{lem:sides}(c), all faces of $\mathcal N$ lie on one side of $\gamma$. The point
$\Phi(q_j)$ lies on the arc between the ends of $\gamma$ not containing $p_j$, i.e.\ in
the closure of the inner side. The face of $\mathcal H$ containing $q_j$ has interior
points arbitrarily close to $q_j$ and away from $\gamma$, so it lies on the inner side.

For (iii), suppose $x\in O(\gamma)$ lay in a face $h\in\mathcal N$. Since $h$ is the
closure of its interior, which lies in $I(\gamma)$, we get $x\in\cl I(\gamma)\subseteq
I(\gamma)\cup\gamma$, a contradiction. A face of $W(\gamma)$ meeting $K$ would be adjacent
or equal to a face of $\mathcal H$, contradicting (i). Finally, $O(\gamma)$ is connected,
$\gamma$ lies in its closure, and every face of $W(\gamma)$ meets $\gamma$. So the union
is connected, and it contains a set near $p_j$.
\end{proof}

\begin{theorem}\label{thm:existence}
Let $G$ satisfy $(\star)$ and let $\mathcal H_0$ be a finite set of faces. Then $G$ has a
wall system in which every face of $\mathcal H_0$ lies in the room $R_0$ and is not
adjacent to any wall face.
\end{theorem}

\begin{proof}
Fix a face $f_*$ and let $\mathcal B_k$ be the set of faces at distance at most $k$ from
$f_*$ in the face adjacency graph. We construct the crosscuts level by level: first
$\gamma_{1,1},\dots,\gamma_{c,1}$, then $\gamma_{1,2},\dots,\gamma_{c,2}$, and so on.

Before constructing $\gamma_{j,k}$, let $\mathcal H$ be a finite connected set of faces
containing $\mathcal H_0$, $\mathcal B_k$, a face containing an edge of each $R_i$,
and all walls constructed so far. Such a set exists because the face adjacency graph is
connected. Let $\gamma_{j,k}$ be the crosscut at $p_j$ given by
Lemma~\ref{lem:crosscut}.

(S1): by Lemma~\ref{lem:crosscut}(i), the new wall is disjoint from, and not adjacent
to, $\mathcal H$, which contains all earlier walls.

(S2): let $\gamma^\circ$ be an earlier crosscut, say $\gamma^\circ=\gamma_{i,l}$. It is contained in
$\bigcup W(\gamma^\circ)\subseteq\bigcup\mathcal H$. By Lemma~\ref{lem:crosscut}(iii), the
connected set $T=O_{j,k}\cup\bigcup W_{j,k}$ avoids $\gamma^\circ$. So $T$ lies on the side
of $\gamma^\circ$ that contains points near $p_j$.
\begin{itemize}
\item If $i\ne j$, this is $I_{i,l}$. So the faces of $W_{j,k}$ lie in $I_{i,l}$, and
$O_{j,k}\cap O_{i,l}=\emptyset$.
\item If $i=j$ (so $l<k$), this is $O_{j,l}$. So the faces of $W_{j,k}$ lie in $O_{j,l}$
and $O_{j,k}\subseteq O_{j,l}$.
\end{itemize}
Conversely, the faces of the earlier wall $W_{i,l}$ belong to $\mathcal H$, so they lie in
$I_{j,k}$ by Lemma~\ref{lem:crosscut}(ii). This gives all statements of (S2).

(S3): $\mathcal B_k\subseteq\mathcal H$ at every step of level $k$, so every face of
$\mathcal B_k$ lies in $I_{j,k}$ for all $j$.

Finally, $\mathcal H_0$ is contained in $\mathcal H$ at every step. So its faces lie on the
inner side of every crosscut and are neither wall faces nor adjacent to wall faces. In
particular they lie in $R_0$.
\end{proof}

%==========================================================================
\section{Proofs of the main results}\label{sec:proofs}

\subsection{Ends and boundary components}

\begin{proposition}\label{prop:ends}
Let $G$ be an infinite $2$-connected plane graph without EAPs.
\begin{enumerate}[(a)]
\item If $\bd$ has at least $n\ge1$ components, then $G$ has at least $n$ ends.
\item If $\bd=\emptyset$, then $G$ has exactly one end.
\item If $\bd$ has exactly $c$ components with $1\le c<\infty$, then $G$ has exactly $c$
ends.
\end{enumerate}
In particular, $G$ is $(k+1)$-indivisible if and only if $\max\{1,c\}\le k$, where
$c\in\{0,1,2,\dots\}\cup\{\infty\}$ is the number of components of $\bd$. For
$c=\infty$ this follows from (a).
\end{proposition}

\begin{proof}
By Lemma~\ref{lem:reductions}(b) we may assume that $G$ is cubic.

(a) The case $n=1$ is easy. Let $S$ be a finite set of vertices. Every component of
$G-S$ contains a neighbour of $S$, since $G$ is connected, and $S$ has only finitely many
neighbours, since $G$ is locally finite. So $G-S$ has finitely many components, and one
of them is infinite. Let
$n\ge2$ and let $R_1,\dots,R_n$ be distinct components of $\bd$. Choose a finite
connected set $\mathcal K$ of faces containing, for each $i$, a face that contains an
edge of $R_i$. Let $S$ be the set of vertices of faces in $\mathcal K$.

Consider in $S^2$ the union $\Gamma$ of the facial cycles of the faces in $\mathcal K$,
the rays $R_1,\dots,R_n$, and the point $\infty$. Each $R_i\setminus\bigcup\mathcal K$
consists of finitely many finite paths and two infinite tails. Regarding each tail as an
edge ending at $\infty$, $\Gamma$ is a finite plane graph on $S^2$. Moreover,
$\Gamma-\infty$ is connected.

By Lemma~\ref{lem:cubic}(d), the outer region $E_i$ bounded by $\widehat R_i$ is a
connected open set disjoint from $\Gamma$ with frontier in $\Gamma$, hence a face of
$\Gamma$. Near $\infty$ it fills the corner between the two tails of $R_i$. So the $2n$
corners of $\Gamma$ at $\infty$ consist of the $n$ corners filled by $E_1,\dots,E_n$ and
$n$ further corners $Q_1,\dots,Q_n$. Since $\Gamma-\infty$ is connected, $\infty$ is not
a cut vertex. Hence distinct corners at $\infty$ belong to distinct faces of $\Gamma$: a
face meeting two corners at $\infty$ would contain a closed curve meeting $\Gamma$ only
in $\infty$ and separating edges at $\infty$. Let $\Psi_s$ be the face of $\Gamma$
containing $Q_s$.

The corner $Q_s$ is bounded by a tail $T$ of some $R_i$, on the side of $T$ facing
$\operatorname{int}\Pi$. Inner vertices of $T$ have degree $2$ in $\Gamma$, so the face
of $\Gamma$ on that side of $T$ is $\Psi_s$ all along $T$. Every face of $G$ not in
$\mathcal K$ that contains an edge of $T$ has its interior in $\Psi_s$. There are
infinitely many such faces, since $T$ is infinite and faces are finite.

If two faces of $G$ not in $\mathcal K$ share an edge $e$, then $e$ is not an edge of
$\Gamma$. Indeed, $e$ lies in two faces, so it is not on $\bd$, and neither face is in
$\mathcal K$. So the two faces lie in the same face of $\Gamma$. Hence the faces of $G$
in $\Psi_1,\dots,\Psi_n$ form $n$ infinite sets, no two of which contain adjacent faces.

Let $P$ be a path in $G-S$. Its edges do not lie in faces of $\mathcal K$, whose edges
have both ends in $S$. Consecutive edges of $P$ meet at a vertex $x\notin S$, and all
faces at $x$ are pairwise adjacent by Lemma~\ref{lem:cubic}(a). So all faces containing
edges of $P$ lie in the same set. Each of the $n$ sets contains infinitely many vertices
outside $S$. Therefore $G-S$ has at least $n$ infinite components.

(b) If $\bd=\emptyset$, then $\Pi$ is closed and has empty frontier, so $\Pi=\R^2$. Let
$S$ be a finite set of vertices and $\mathcal K$ the set of faces meeting $S$. Add to
$\mathcal K$ the finitely many faces in bounded components of
$\R^2\setminus\bigcup\mathcal K$. Then $U=\R^2\setminus\bigcup\mathcal K$ is connected.
As in Step~1 of the proof of Lemma~\ref{lem:crosscut}, the faces with interior in $U$
form a connected set, and their facial cycles avoid $S$. They contain all but finitely
many vertices. So $G-S$ has exactly one infinite component.

(c) By (a), $G$ has at least $c$ ends. For the converse, take the wall system of
Theorem~\ref{thm:existence}, with the notation of its proof. Let $S$ be a finite set of
vertices, and choose $k$ such that all faces meeting $S$ lie in $\mathcal B_{k-1}$. For
each $j$ consider the faces whose interiors lie in $O_{j,k}$. They form a connected
set, by the argument of Step~1 of Lemma~\ref{lem:crosscut}.

Their vertices avoid $S$. Suppose a vertex $x\in S$ lay on such a face. It also lies on
a face of $\mathcal B_{k-1}\subseteq I_{j,k}$, so $x\in\gamma_{j,k}$. Then that face of
$\mathcal B_{k-1}$ would belong to $W_{j,k}$, contradicting
Lemma~\ref{lem:crosscut}(i).

So for each $j$, the vertices of these faces lie in one component of $G-S$. Every
other vertex lies only on faces that are in $I_{j,k}$ for all $j$, since each face lies
on one side of each crosscut. There are only finitely many such faces. Hence $G-S$ has at most $c$ infinite components.

The last statement follows since $G$ is $(k+1)$-indivisible exactly when it has at most
$k$ ends.
\end{proof}

\subsection{Proofs of Theorems~\ref{thm:A}, \ref{thm:B} and~\ref{thm:C}}

\begin{proof}[Proof of Theorem~\ref{thm:A}]
By Lemma~\ref{lem:reductions}(b) we may assume that $G$ is cubic. If $\bd=\emptyset$,
every edge lies in exactly two faces by Lemma~\ref{lem:faces}(b), so the facial cycles
form a CDC. Otherwise $G$ satisfies $(\star)$, and Theorems~\ref{thm:existence}
and~\ref{thm:wallsystem} give a CDC.
\end{proof}

\begin{proof}[Proof of Theorem~\ref{thm:B}]
By Lemma~\ref{lem:reductions}(a) it suffices to find a CDC of every block $B$. Each
block has a $2$-basis and at most as many ends as $G$. We distinguish four cases.
\begin{itemize}
\item If $B$ is a loop, it is covered by itself twice.
\item If $B$ has exactly two vertices, it consists of $m\ge2$ parallel edges
$e_1,\dots,e_m$, since $G$ is bridgeless. The circuits $e_1e_2,e_2e_3,\dots,e_me_1$
form a CDC.
\item If $B$ is finite and has at least three vertices, it is planar by MacLane's
criterion~\cite{MacLane37}. The face boundaries of a plane embedding, including the
unbounded face, form a CDC, since $B$ is $2$-connected.
\item If $B$ is infinite, it is $2$-connected and locally finite. Split each member of
its $2$-basis into edge-disjoint circuits; this gives a $2$-basis consisting of
circuits. By Thomassen's theorem~\cite{Thomassen80} (see~\cite[Theorem~3.1]{CGMT}),
$B$ has a plane embedding in which every compact set meets only finitely many vertices
and edges. In particular, this embedding has no EAPs. By
Proposition~\ref{prop:ends}(a), the boundary of this embedding has at most as many
components as $B$ has ends, hence finitely many. Theorem~\ref{thm:A} applies.
\end{itemize}
\end{proof}

\begin{proof}[Proof of Theorem~\ref{thm:C}]
\emph{Reduction.} Apply the construction of Lemma~\ref{lem:reductions}(b), but blow up
only vertices that do not lie on a member of $\mathcal S$. The members of $\mathcal S$
survive unchanged, up to suppressed vertices of degree $2$, and a CDC of the new graph
containing them induces a CDC of $G$ containing them. So we may assume that all vertices
have degree $3$, except finitely many vertices on members of $\mathcal S$. These \emph{exceptional} vertices are
not on $\bd$, so they have no outer corner. The partial blow-up preserves the number of
boundary components, by the argument of Lemma~\ref{lem:reductions}(b), which relies on
Lemma~\ref{lem:faces}(d).

The results of Sections~\ref{sec:prelim} and~\ref{sec:walls} for cubic graphs remain
valid for such graphs. Cubicity enters only through
Lemma~\ref{lem:cubic}(a), which is used in the following places:
\begin{itemize}
\item Lemma~\ref{lem:cubic}(b). The face adjacency graph is connected in general, by
Lemma~\ref{lem:faces}(e). The connectivity of $\operatorname{int}\Pi$
follows from it, because at an exceptional vertex all corners are faces, and they form
a cyclic sequence of consecutively adjacent faces.
\item Lemma~\ref{lem:cubic}(c) and~(d). Only vertices of $\bd$ are involved there, and
these have degree~$3$.
\item Step~1 of the proof of Lemma~\ref{lem:crosscut}, and the sentence ``A face of
$W(\gamma)$ meeting $K$ would be adjacent or equal to a face of $\mathcal H$'' in
Step~4. Here Lemma~\ref{lem:cubic}(a) is applied to two faces sharing a vertex $x$. If
$x$ is exceptional and all faces at $x$ belong to $\mathcal H$, the conclusion of those
steps holds trivially, because then both faces lie in $\mathcal N$.
\end{itemize}
We shall therefore ensure that all faces at exceptional vertices belong to the sets
$\mathcal H$ used in Theorem~\ref{thm:existence}. If $\bd=\emptyset$,
replace in what follows the wall system by the trivial labelling $\lambda(f)=\{f\}$ of
all faces outside $\mathcal Q$, with $R_0$ deleted from the labels of faces in
$\mathcal Q$. The computation below goes through unchanged.

\emph{A disc around $\mathcal S$.} Let $\mathcal Q_1$ be a finite connected set of faces
containing all faces that contain an edge or a vertex of a member of $\mathcal S$. Let
$\mathcal Q$ be obtained from $\mathcal Q_1$ by adding the finitely many faces in bounded
components of $\R^2\setminus\bigcup\mathcal Q_1$. Outer regions of $G$ are unbounded, so
they lie in the unbounded component. Then $o=\R^2\setminus\bigcup\mathcal Q$ is connected.

Let $\Gamma$ be the union of the facial cycles of the faces in $\mathcal Q$. It is a
finite connected plane graph whose faces are the faces of $\mathcal Q$ and $o$. It is
bridgeless, because every edge of $\Gamma$ lies in a face of $\mathcal Q$ and no face of
$G$ lies on both sides of an edge. Every edge of a member of $\mathcal S$ lies in two
faces of $G$, both in $\mathcal Q$, and hence not on the frontier of $o$. Therefore the
cycle $C=\sum_{f\in\mathcal Q}f$, which is the frontier of $o$, is edge-disjoint from all
members of $\mathcal S$, and $\mathcal D_C=\mathcal Q$.

Apply Lemma~\ref{lem:finitestrong} to $\Gamma$, $o$ and $\mathcal S\cup\{C\}$, with fresh
indices. We obtain $\kappa$ with $\kappa(o)=\emptyset$, indices $i_Z$ ($Z\in\mathcal S$),
and an index $q=i_C$ lying in $\kappa(f)$ for every $f\in\mathcal Q$. If $f\in\mathcal Q$
has an edge on the frontier of $o$, then $|\kappa(f)|=|\kappa(f)\sd\kappa(o)|=2$, so
$\kappa(f)=\{q,t_f\}$ for some index $t_f$.

\emph{Gluing.} By Theorem~\ref{thm:existence} with $\mathcal H_0=N[\mathcal Q]$, there is a
wall system such that the faces of $N[\mathcal Q]$ lie in $R_0$ and are not adjacent to
wall faces. We may also assume that $\mathcal H$ contains all faces at exceptional
vertices, since they lie in $\mathcal Q$. Let $\lambda$ be the labelling from the proofs of
Lemma~\ref{lem:rooms} and Theorem~\ref{thm:wallsystem}, modified on $\mathcal Q$ by
\[
\lambda(f)=\{R_0\}\cup\bigl(\kappa(f)\setminus\{q\}\bigr)\qquad(f\in\mathcal Q).
\]
We check (L1)--(L3).
\begin{itemize}
\item Adjacent faces of $\mathcal Q$ satisfy $\lambda(f)\sd\lambda(f')=\kappa(f)\sd
\kappa(f')$, which has size $2$.
\item If $f\in\mathcal Q$ is adjacent to $g\notin\mathcal Q$, then $g\in N[\mathcal Q]$
is a room face of $R_0$ with $\lambda(g)=\{R_0,g\}$. The common edge lies on the frontier
of $o$. So $\lambda(f)=\{R_0,t_f\}$ and $\lambda(f)\sd\lambda(g)=\{t_f,g\}$.
\item A face $f\in\mathcal Q$ containing an edge of $\bd$ has that edge on the frontier
of $o$, so $|\lambda(f)|=|\{R_0,t_f\}|=2$.
\item All other cases are as in the proof of Theorem~\ref{thm:wallsystem}, and (L3) holds
because the new indices are used only on the finite set $\mathcal Q$.
\end{itemize}
By Proposition~\ref{prop:labels} we obtain a CDC. For $Z\in\mathcal S$ it contains
$\sum_{f:\,i_Z\in\lambda(f)}f=\sum_{f\in\mathcal D_Z}f=Z$.
\end{proof}

%==========================================================================
\section{Short cycle double covers}\label{sec:short}

For finite plane graphs in which every face, including the outer one, has at most $K$
edges, the facial cycles form a CDC by cycles of length at most $K$. The interesting
question concerns graphs whose outer face is unrestricted.

\begin{conjecture}\label{conj:short}
For every $K$ there is a constant $C(K)$ with the following property. Every finite
bridgeless plane graph with maximum degree at most $K$, all of whose bounded faces have
at most $K$ edges, has a CDC by cycles of length at most $C(K)$.
\end{conjecture}

\begin{proposition}\label{prop:compact}
Suppose Conjecture~\ref{conj:short} holds for some $K$. Then every infinite
$2$-connected plane graph without EAPs, with maximum degree at most $K$ and with every
face of at most $K$ edges, has a CDC by cycles of length at most $C(K)$. No assumption
on $\bd$ is needed.
\end{proposition}

\begin{proof}
Fix a face $f_*$. Let $\mathcal B_n$ be the set of faces at distance at most $n$ from
$f_*$ in the face adjacency graph, together with the faces in bounded components of
$\R^2\setminus\bigcup(\text{these faces})$. Then $\mathcal B_n$ is finite and connected,
and $\R^2\setminus\bigcup\mathcal B_n$ is connected. Let $G_n$ be the union of the facial
cycles of the faces in $\mathcal B_n$. It is a finite bridgeless plane graph whose
bounded faces are the faces of $\mathcal B_n$. So by the conjecture $G_n$ has a CDC
$\Omega_n$ by cycles of length at most $C=C(K)$.

Decompose every member of $\Omega_n$ into edge-disjoint circuits. This gives a CDC of
$G_n$ by circuits of length at most $C$, which we again call $\Omega_n$. For an edge $e$
of $G$, let $\mathcal Z(e)$ be the set of circuits of $G$ of length at most $C$
containing $e$. It is finite, since $G$ is locally finite and circuits are connected.
(The corresponding set of cycles would be infinite, since a cycle may be disconnected.)
For every edge $e$ of $G_n$ let $\phi_n(e)$ be the multiset of the two members of
$\Omega_n$ containing $e$; it is a multiset of elements of $\mathcal Z(e)$. Every edge of $G$ lies in $G_n$ for large
$n$, and $\phi_n(e)$ ranges over a finite set. By a diagonal argument there is a
subsequence along which, for every edge $e$, $\phi_n(e)$ is eventually constant, equal
to $\phi(e)$ say.

For a circuit $Z$ of length at most $C$, the number of times $Z$ occurs in $\Omega_n$ can
be read off from $\phi_n(e)$ for any $e\in Z$. Since $Z$ has finitely many edges, these
readings agree for all large $n$ in the subsequence, and the common value $m(Z)$ can be
read off from $\phi(e)$ for any $e\in Z$. The family in which each such $Z$ occurs
$m(Z)$ times covers every edge $e$ exactly twice, namely by the members of $\phi(e)$.
\end{proof}

The operations of Lemma~\ref{lem:reductions}(b) at most double face lengths, and they
produce a cubic graph. So Conjecture~\ref{conj:short} for $K'=\max\{3,2K\}$, together
with Proposition~\ref{prop:compact}, would give finite cycle double covers of all
infinite $2$-connected plane graphs without EAPs whose faces have at most $K$ edges,
regardless of the number of ends.

%==========================================================================
\section{Concluding remarks and open problems}\label{sec:final}

\paragraph{Infinitely many ends.} The finiteness of the number of boundary components
enters through Lemma~\ref{lem:model} and the resulting organisation of the walls
around finitely many punctures. It also enters through Lemma~\ref{lem:crosscut},
which needs a point on every component of $\bd$, and through the finiteness of the
room $R_0$. Lemmas~\ref{lem:rooms} and~\ref{lem:walllabel}
are local and do not depend on it. With infinitely many boundary components the
complement of a large finite set of faces still has only finitely many components, but
each of them may have several ends. So the walls would have to be organised along a tree.
We conjecture that this can be done.

\begin{conjecture}
Every connected locally finite bridgeless graph with a $2$-basis has a cycle double
cover.
\end{conjecture}

\paragraph{Infinite families.} Theorem~\ref{thm:C} concerns finite families. In the
language of Proposition~\ref{prop:labels}, an infinite family $\mathcal S$ of
edge-disjoint cycles extends to a CDC if and only if there is a labelling satisfying
(L1)--(L3) and, for each $Z\in\mathcal S$, an index $i_Z$ with
$\{f:i_Z\in\lambda(f)\}=\mathcal D_Z$.

\begin{problem}
Characterise the infinite families of edge-disjoint cycles in graphs as in
Theorem~\ref{thm:A} that extend to a cycle double cover.
\end{problem}

\paragraph{Number of cycles.} A finite bridgeless planar graph has a CDC consisting of
three even subgraphs. In the infinite setting one may ask for a CDC that is the union of
three families, each consisting of pairwise edge-disjoint finite cycles and locally
finite (every vertex in finitely many members). In terms of labellings, this asks for a
$3$-colouring of the index set such that the two indices of every set
$\lambda(f)\sd\lambda(f')$ in (L1), and of every $\lambda(f)$ in (L2), receive different
colours.

\begin{problem}
Does every graph as in Theorem~\ref{thm:A} admit a CDC that is the union of three locally
finite families of pairwise edge-disjoint finite cycles?
\end{problem}

\paragraph{Infinite cycles.} Consider the topological cycle space of Diestel and
K\"uhl~\cite{DK04a,Diestel05}, in the setting of Theorem~\ref{thm:A}. If $\bd$ is
connected, then $\bd$ together with the unique end is an infinite circle. If $\bd$ has
$c\ge2$ components, one can show that the two tails of each component converge to
different ends, which correspond to the punctures of Lemma~\ref{lem:model}. So each
component together with its two ends is an arc, and the union
of all of them is one infinite circle. In either case, this circle together with the
facial cycles covers every edge exactly twice.
The point of the present paper is that \emph{finite} cycles suffice.

\section*{Acknowledgements}

In preparing this revision the author used Claude, an AI assistant developed by Anthropic. It was used to identify errors and gaps in an earlier version of the manuscript, to draft revised exposition and proofs (in particular the face-labelling framework of Section 3, the wall construction of Section 4, and the proofs in Section 2), to check references, and to carry out an independent internal review of the revised text. All mathematical content has been checked by the author, who takes full responsibility for the correctness of the results and for the content of this paper.

\end{document}